\documentclass[11pt]{article}
\usepackage{graphicx}
\usepackage{color}
\usepackage{amsmath}
\usepackage{amssymb}
\usepackage{amscd}
\usepackage{framed}
\usepackage{bbm}
\usepackage{tcolorbox}

\usepackage{fancyhdr,a4wide}
\usepackage{amsthm}

\newcommand{\R}{\mathbb{R}}
\newcommand{\inr}[1]{\left\langle #1 \right\rangle}

\newcommand{\E}{\mathbb{E}}

\newcommand{\eps}{\varepsilon}

\newcommand{\wht}{\widehat}

\newtheorem{Theorem}{Theorem}[section]
\newtheorem{Lemma}[Theorem]{Lemma}

\newtheorem{Definition}[Theorem]{Definition}

\newtheorem{Corollary}[Theorem]{Corollary}
\newtheorem{Remark}[Theorem]{Remark}
\newtheorem{Example}[Theorem]{Example}
\newtheorem{Assumption}{Assumption}[section]

\numberwithin{equation}{section}

\def \proof {\noindent {\bf Proof.}\ \ }

\def \endproof
{{\mbox{}\nolinebreak\hfill\rule{2mm}{2mm}\par\medbreak}}

\begin{document}

\title{An (almost) optimal learning procedure in heavy-tailed problems}

\author{Shahar Mendelson \thanks{Department of Mathematics, Texas A\&M, USA. Email: \ shahar.mendelson@gmail.com} \thanks{AI declaration: I believe that there should be a clear separation between AI-aided articles and articles that are based solely on human endeavours. With such a binary choice, calibrating the degree of AI involvement is not an issue. This article had absolutely no AI involvement --- not even at the level of identifying misprints.}}
\maketitle
\begin{abstract}
Consider the classical setup of a learning problem in a compact, convex class of functions and with respect to the squared loss---and when the random variable involved can be heavy-tailed. It was shown in \cite{BartMen27} that if the learner has access to more (rather minimal) information on the function class, the sample complexity is governed by parameters that are often significantly smaller than the Rademacher complexities. 

We improve the results from \cite{BartMen27} and obtain an almost optimal sample complexity/error estimate by removing a `global' complexity parameter that was needed there. The resulting bound depends on the behaviour of the limiting gaussian process indexed by the underlying class. Also, in contrast to \cite{BartMen27}, the estimate holds for relatively general loss functions rather than just for the squared loss, and for classes that need not be convex as long as the problem satisfies a geometric condition that is considerably weaker than convexity. 

The proof requires the introduction of a new learning procedure which is based on iterative improvements and the \emph{Generic Chaining} mechanism. Each iteration step consists of a tournament, and the outcome of a match is determined by combining optimal mean estimation functionals along an approximating chain. 
\end{abstract}

\section{Introduction}
In the standard learning scenario, the learner is given a class of functions $F$ defined on a probability space $(\Omega,\mu)$. And while the set $\Omega$ is known to the learner, the underlying measure $\mu$ is not. For an unknown target random variable $Y$, the learner attempts to find some function in $F$ that is (almost) the best in the class, in the following sense: let $\ell$ be a (given) loss function, i.e., it is nonnegative, even, increasing in $\R_+$ and satisfies that $\ell(0)=0$. The `best possible' in $F$ (assuming that such a function, denoted by $f^*$, exists) satisfies that 
$$
\E \ell(f^*(X)-Y) = \inf_{f \in F} \E \ell(f(X)-Y),
$$
where $X$ is distributed according to $\mu$ and the expectation is taken with respect to the joint distribution $(X,Y)$. 

The goal is to identify a function in $f$ that is either close to $f^*$ in $L_2(\mu)$ (the so-called \emph{estimation problem}) or that $\E \ell(f(X)-Y)$ is close to $\inf_{h \in F} \E \ell(h(X)-Y)$ (the \emph{prediction problem}). 

The main difficulty in prediction and estimation problems---and the reason why these are not problems in Approximation Theory---, is the nature of the information the learner has access to. Instead of knowing $X$ and $Y$, the learner receives as data a random sample ${\cal D}_N=(X_i,Y_i)_{i=1}^N$, selected according to the joint distribution $(X,Y)$. Using that sample and knowing the class $F$, the loss function $\ell$ and the underlying set $\Omega$, the learner has to choose some $\widehat{f} \in F$. For the triplet $(F,X,Y)$ and the loss $\ell$, the success of the learner's choice ---the so-called \emph{learning procedure}---, is measured by the tradeoff between the accuracy and the confidence of that choice. More accurately, given a sample size $N$, a procedure $\widehat{f}$ performs with accuracy $\eps$ and confidence $1-\delta$ if, with probability at least $1-\delta$ with respect to the samples ${\cal D}_N$, 
$$
\left\|\widehat{f}-f^*\right\|_{L_2} \leq \sqrt{\eps} \ \ \ {\rm for \ the \ estimation \ problem},
$$
and
$$
\E \left(\ell(\widehat{f}(X)-Y) | {\cal D}_N \right) - \E \ell(f^*(X)-Y) \leq \eps \ \ \ {\rm for \ the \ prediction \ problem}.
$$ 
In a formulation that is more common in Computer Science literature, one is given the wanted accuracy and confidence parameters $\eps$ and $\delta$. The \emph{sample complexity} of the problem is the smallest $N$ for which, with probability at least $1-\delta$, 
$$
\left\|\widehat{f}-f^*\right\|_{L_2} \leq \sqrt{\eps}, \ \ {\rm and} \ \ \E \left(\ell(\widehat{f}(X)-Y) | {\cal D}_N \right) - \E \ell(f^*(X)-Y) + \eps
$$ 
for the estimation and prediction problems respectively. 

\vskip0.3cm

The prediction and estimation problems have been the subject of extensive work over the last $60$ years or so---and it would be impossible to survey the vast literature on the considerable progress that has been made towards a solution of these problems over the years. The main interest has always been to identify the right notions of `complexity' of the class $F$ and how those affect the error rate/sample complexity. Another crucial aspect was how to deal with problems that involve heavy-tailed random variables. 

Naturally, the loss that has attracted the most interest over the years was the squared one: $\ell(t)=t^2$. 

\vskip0.3cm
Our starting point is the current state-of the art estimate from \cite{LugMen20} for learning in a heavy-tailed scenario in a compact, convex class with respect to the squared loss. 

\subsection{The current state-of-the-art}
The estimate from \cite{LugMen20} is based on additional (and rather minimal) norm-equivalence assumptions on the triplet $(F,X,Y)$. To formulate those, recall that for a random variable $Z$, 
$$
\|Z\|_{L_p} = \E \left( \E |Z|^p \right)^{1/p}.
$$ 
\begin{Assumption} \label{ass:norm-equivalence-squared}
There is a constant $L$ for which, 
\begin{description}
\item{$(1)$} For any $f,h \in F$, $\|(f-h)(X)\|_{L_4} \leq L\|(f-h)(X)\|_{L_2}$;
\item{$(2)$} For any $f \in F$, $\|f(X)-Y\|_{L_4} \leq L\|f(X)-Y\|_{L_2}$. 
\end{description}
\end{Assumption}

\begin{Remark}
Note that Assumption \ref{ass:norm-equivalence-squared} can hold even if all the random variables involved are heavy tailed. Several natural examples of that nature can be found in \cite{LugMen20}. 
\end{Remark}

\vskip0.3cm
In addition, the result from \cite{LugMen20} requires another assumption that is less orthodox, though still quite reasonable:

\begin{Assumption} \label{ass:non-standard-2-quad}
The learner is given a-priori information on the noise level of the problem: some $\gamma>0$ that satisfies $\|f^*(X)-Y\|_{L_2} \leq \gamma$.
\end{Assumption}
The reason for the name `noise level' is straightforward: consider a target $Y$ that consists of \emph{independent additive noise}, i.e., $Y=f_0(X)+W$, where $f_0 \in F$ and $W$ is centred and independent of $X$. Then for the choice of the squared loss, we have that $f^*=f_0$ and $\|f^*(X)-Y\|_{L_2}^2$ is the variance of $W$. 

\begin{Remark}
Even if an upper estimate on the noise level is not given to the learner as additional information, it is still possible to estimate it from the given random data---see, e.g., \cite{BartMen27}---though one has to make sure that the estimates are sufficiently sharp, something that is far from obvious.
\end{Remark}

The \emph{Rademacher complexities} are parameters that `code' the difficulty of the learning problem associated with the triplet $(F,X,Y)$. They capture the `intrinsic complexity' of the given class of functions relative to the underlying distribution, as well as the interaction between class members and the target. 

To define the Rademacher complexities, let $(\eps_i)_{i=1}^N$ be independent, symmetric, $\{-1,1\}$-valued random variables that are independent of $(X_i,Y_i)_{i=1}^N$.
For $r>0$, set
$$
\Phi_N(r) = \E \sup_{u \in {\rm star}(F-F) \cap rD} \left| \frac{1}{\sqrt{N}} \sum_{i=1}^N \eps_i u(X_i) \right| ,
$$
where $D = \left\{ f : \|f\|_{L_2} \leq 1 \right\}$ is the $L_2$ unit ball, $F-F=\{ f-h : f,h\in F\}$ and ${\rm star}(A)$ is the star-shaped hull of $A$ around $0$, that is, ${\rm star}(A)=\{\lambda a : 0 \leq \lambda \leq 1, \ a \in A\}$. 
\vskip0.3cm
In a similar fashion, let $\xi= f^*(X)-Y$, set $\xi_i=f^*(X_i)-Y_i$, and put
$$
\Phi_{N,\xi} (r) = \E \sup_{u \in {\rm star}(F-F) \cap rD} \left| \frac{1}{\sqrt{N}} \sum_{i=1}^N \eps_i \xi_i u(X_i)  \right| . 
$$

\begin{Definition} \label{def:rademacher}
For $\kappa>0$ let
\begin{equation} \label{eq:emp-r-Q}
r_{\mathcal{Q}}^{\rm rad}(\kappa)
= \inf\left\{ r>0: \Phi_N(r)  \leq \kappa \sqrt{N} r\right\}
\end{equation}
and
\begin{equation} \label{eq:emp-r-M}
r_{\mathcal{M}}^{\rm rad}(\kappa)  = \inf\left\{ r>0: \Phi_{N,\xi}(r) \leq \kappa \sqrt{N} r^2\right\}.
\end{equation}
The fixed points $r_{\mathcal{Q}}^{\rm rad}(\kappa)$ and $r_{\mathcal{M}}^{\rm rad}(\kappa)$ are the \emph{Rademacher complexities} associated with the triplet $(F,X,Y)$.
\end{Definition}

If $F$ is convex, as is the case in the learning scenario in \cite{LugMen20},  the set $F-F$ is star-shaped around $0$; hence, ${\rm star}(F-F)=F-F$. And in the general case, the reason for considering the (slightly larger) set ${\rm star}(F-F)$ is regularity: the sets 
$$
\left(\frac{1}{r}{\rm star}(F-F) \right)  \cap D
$$
become `richer' as $r$ decreases, implying that $\frac{1}{r}\Phi_N(r)$ is a decreasing function of $r$. 
Thanks to the monotonicity of $\frac{1}{r}\Phi_N(r)$, it follows that $r_{\mathcal{Q}}^{\rm rad}(\kappa)$ is a solution to the equation $\Phi_N(r)  = \kappa \sqrt{N} r$. Indeed, when $r \geq r_{\mathcal{Q}}^{\rm rad}(\kappa) $ we have that $\Phi_N(r)  \leq \kappa \sqrt{N} r$; and when $r \leq r_{\mathcal{Q}}^{\rm rad}(\kappa) $ the reverse inequality holds. 
In a similar fashion, $r_{\mathcal{M}}^{\rm rad}(\kappa)$ is also fixed point: for $r \geq r_{\mathcal{M}}^{\rm rad}(\kappa)$ we have that $\Phi_{N,\xi}(r) \leq \kappa \sqrt{N} r^2$; and when $r \leq r_{\mathcal{M}}^{\rm rad}(\kappa)$ the reverse inequality holds.

\vskip0.3cm

In addition to the Rademacher complexities, the bounds from \cite{LugMen20} require two entropic fixed points. To define those fixed points, consider $A \subset L_2$ and $r>0$, and set ${\mathcal M}(A,rD)$ to be the cardinality of a maximal $r$-separated subset of $A$. Let ${\mathcal N}(A,rD)$ be the cardinality of a minimal $r$ cover of $A$---both with respect to the $L_2$ norm. 

\begin{Definition}
For $\theta,\beta,\gamma>0$ let
\begin{equation} \label{eq:covering-fixed-point-1}
\lambda_{\mathcal{Q}}(\theta,\beta) =  \inf\left\{ r>0: \log {\mathcal M}({\rm star}(F-F) \cap rD,\beta r D) \leq \theta^2 N\right\},
\end{equation}
and
\begin{equation} \label{eq:covering-fixed-point-2}
\lambda_{\mathcal{M}}(\theta,\beta,\gamma) =  \inf\left\{ r>0: \log {\mathcal M}({\rm star}(F-F) \cap rD,\beta r D) \leq \theta^2 N \frac{r^2}{\gamma^2} \right\}.
\end{equation}
\end{Definition}

The following theorem is the main result in \cite{LugMen20} on learning in a heavy-tailed scenario. To formulate it, set for any $f \in F$
$$
{\cal L}_f(X,Y) = \ell\left(f(X)-Y\right) - \ell\left(f^*(X)-Y\right).
$$

\begin{Theorem} \label{thm:main-LugMen}
There are constants $c,c_0,c_1$ and $c_2$ that depend only on $L$ for which the following holds.
Let $F \subset L_2$ be a compact convex class, and set $\ell$ to be the squared loss. Under Assumption \ref{ass:norm-equivalence-squared} and Assumption \ref{ass:non-standard-2-quad}, put
\begin{equation} \label{eq:fixed-points-LugMen}
r_{\rm rad}^*=\max\left\{\lambda_{\mathcal{Q}}(c_1,c_2),\lambda_{\mathcal{M}}(c_1,c_2,\gamma),r_{\mathcal{Q}}^{\rm rad}(c_1),r_{\mathcal{M}}^{\rm rad}(c_1/\gamma) \right\}~,
\end{equation}
and fix $r \geq 2r_{\rm rad}^*$. There exists a learning procedure that, given the data
${\mathcal D}_N=(X_i,Y_i)_{i=1}^N$ and the values of $L$, $\gamma$ and $r$, selects a
function $\widehat{f} \in F$ which satisfies that with probability at least
$$
1-\exp\left(-c_0N \min\left\{1,\frac{r^2}{\gamma^2}\right\}\right),
$$

$$
\|\widehat{f}-f^*\|_{L_2} \leq c r \ \ {\rm  and } \ \
\E \left({\cal L}_{\widehat{f}} \, | \, {\mathcal D}_N \right) \leq cr^2.
$$
\end{Theorem}

An alternative formulation of Theorem \ref{thm:main-LugMen} is the following sample complexity estimate. It is based on the fact that $r_{\rm rad}^*$ decreases with $N$.

\begin{Corollary} \label{cor:main-LugMen}
Using the above notation and assumptions, there are constants $c_3$ and $c_4$ that depend on $L$ for which the following holds. Given $\eps$ and $\delta$, let $N_0(\eps)$ be the smallest integer for which $r_{\rm rad}^* \leq c_3 \sqrt{\eps}$. If
$$
N \geq N_0(\eps) + c_4\left(\frac{\gamma^2}{\eps}+1\right) \log\left(\frac{2}{\delta}\right),
$$
then with probability at least $1-\delta$,
$$
\|\widehat{f}-f^*\|_{L_2} \leq  \sqrt{\eps} \ \ \ {\rm  and } \ \ \
\E \left({\cal L}_{\widehat{f}} \, | \, {\mathcal D}_N \right) \leq \eps.
$$
\end{Corollary}

Theorem \ref{thm:main-LugMen} and Corollary \ref{cor:main-LugMen} are the current state-of-the-art estimates for learning in a convex class with respect to squared loss. However, a surprising alternative was recently explored in \cite{BartMen27}, which gives hope that these estimates could be improved.  
\subsection{Do we really need the Rademacher complexities?}
The path outlined in \cite{BartMen27} seems completely unreasonable at first sight. The idea is that a little more information on $F$ can lead to significantly stronger error bounds. And rather than the Rademacher complexities---which are given in terms of the empirical oscillation function $\Phi_N$---, the key object is the (better behaved) limit as $N \to \infty$ of $\Phi_N$: the oscillation of the limiting gaussian process. 
\begin{Definition}
For $F \subset L_2$, let $\{G_h : h \in {\rm star}(F-F)\}$ be the gaussian process indexed by $F-F$  whose covariance is endowed by $L_2$, and put
\begin{equation} \label{eq:r-*-theta}
r_*(\theta,\gamma)=\inf \left\{ r : \E \sup_{w \in {\rm star}(F-F) \cap r D} G_w \leq \theta \sqrt{N} r \min \left\{1,\frac{r}{\gamma}\right\} \right\}.
\end{equation}

\end{Definition}

Once again, by the star-shape property, if $r \geq r_*(\theta,\gamma)$ then
$$
\E \sup_{h \in {\rm star}(F-F) \cap rD} G_h \leq \theta \sqrt{N} r \min \left\{1,\frac{r}{\gamma}\right\},
$$
and if $r \geq r_*(\theta,\gamma)$ then the reverse inequality holds. 

\vskip0.3cm

The theory of gaussian processes, and specifically, Talagrand's majorizing measures theorem \cite{MR906527} (see also the exposition in \cite{talagrand2021upper}), implies that the oscillation function 
$$
\E \sup_{w \in {\rm star}(F-F) \cap r D} G_w
$$ 
is a purely metric object: it is determined by the $L_2$ structure of ${\rm star}(F-F)$. In contrast, the function $\Phi_N$ is sample dependent, and can be much more `volatile'---especially when the underlying distribution is heavy-tailed (see, e.g., the example in Sec. 6 in \cite{BartMen27}).  

\vskip0.3cm

The additional information the learner has access to is on distances within $F$. This information is not a part of the standard learning scenario, but at the same time it appears frequently in applications. 

\begin{Assumption} \label{ass:non-standard-1}
The learner can crudely approximate $L_2$ distances within the function class $F$. In other words, there is a distance oracle $d$ that is a metric (and therefore, $d(f,h)=d(h,f)$) the learner has access to, and for every $f,h \in F$, 
$$
\kappa_0 \|f-h\|_{L_2} \leq d(f,h) \leq \kappa_0^{-1} \|f-h\|_{L_2}
$$
for some absolute constant $\kappa_0$. 
\end{Assumption}

Thanks to Assumption \ref{ass:non-standard-1}, the learner can construct separated sets and covers with respect to the metric $d$. The learner also has enough `metric information' to construct admissible sequences in the sense of the \emph{Generic Chaining} mechanism. And, because of the equivalence between the metric $d$ and the $L_2$ distance, such constructions lead to covers, separated sets and admissible sequences with respect to $L_2$ distance. 
\begin{Remark}
It is important to stress that such metric constructions are highly nontrivial---to the extent that they are (at least at this point in time) computationally unfeasible.
\end{Remark}
To give an example of a situation in which Assumption \ref{ass:non-standard-1} holds, let $T \subset \R^d$, set $X$ to be a random vector in $\R^d$ and put $F_T = \left\{ \inr{\cdot,t} : t \in T\right\}$. Assumption \ref{ass:non-standard-1} is satisfied once the learner has some coarse information on the covariance of $X$: for any $t \in \R^d$, $\|\inr{X,t}\|_{L_2} = \|\Sigma_X^{1/2} t\|_2$. Hence, some a-priori information on the extremal singular values of $\Sigma_X$ suffices in the context of Assumption \ref{ass:non-standard-1}. As it happens, there are many natural examples in which the learner knows that and much more. Indeed, there are standard problems in Signal Processing where the covariance of $X$ is part of the given information. If, for instance, $X$ is isotropic (a natural choice in many of these problems), the learner has complete access to $L_2$ distances, as those coincides with the Euclidean ones.  
\begin{Remark}
Obviously, having coarse information on the covariance of $X$ is much weaker than knowing $X$---which can still be heavy tailed regardless of its covariance.  
\end{Remark}
\vskip0.3cm
The last ingredient needed for the formulation of the main result from \cite{BartMen27} is an entropic fixed point.
Let
\begin{align}
\label{eq:def.lambda.our}
\lambda_*(\theta,\gamma) = \inf\left\{ r>0 : \log \mathcal{M}(F, rD)
\leq \theta  N \min\left\{1, \frac{r^2}{\gamma^2} \right\} \right\}.
\end{align}
Note that the entropic fixed point in \eqref{eq:def.lambda.our} is different from the ones in \eqref{eq:covering-fixed-point-1} and \eqref{eq:covering-fixed-point-2}: the former is a `global' quantity while the latter are `local' ones. 

\begin{Theorem} \label{thm:Bartl-Men} \cite{BartMen27}
There are absolute constants $c_0,c_1,c_2$ and $c_3$ that depend on $\kappa_0$ and $L$ for which the following holds. Let $F \subset L_2$ be a compact, convex class of functions, set $\ell$ be the squared loss and assume that the triplet $(F,X,Y)$ satisfies Assumption \ref{ass:norm-equivalence-squared} and Assumption \ref{ass:non-standard-1}. For 
$$
r \geq c_0\max\left\{r_*(c_1,\sigma),\lambda_*(c_1,\sigma)\right\}
$$
there is a procedure $\widehat{f} \in F$ that, given the data
${\mathcal D}_N=(X_i,Y_i)_{i=1}^N$, the distance oracle $d$, and the values of $L$, $\kappa_0$ and $r$, 
satisfies that with probability at least
$$
1-\exp\left(-c_2N \min\left\{1,\frac{r^2}{\sigma^2}\right\}\right),
$$

$$
\|\widehat{f}-f^*\|_{L_2} \leq c_3 r \ \ \ {\rm  and } \ \ \
\E \left({\cal L}_{\widehat{f}} \, | \, {\mathcal D}_N \right) \leq c_3r^2.
$$
\end{Theorem}

The main message of Theorem \ref{thm:Bartl-Men} is that with additional information on $L_2$ distances within the underlying class, one may completely remove the Rademacher complexities from the picture. That is \emph{totally unexpected}, as the existence of a crude distance oracle (Assumption \ref{ass:non-standard-1}) says nothing about fine interactions between class members and the target, and therefore the additional information the learner has is purely `intrinsic'. 

At the same time, Theorem \ref{thm:Bartl-Men} has an unsatisfactory facet: the fact that \eqref{eq:def.lambda.our} is not a local parameter. And while there are many natural situations in which such a global parameter is not restrictive, it goes against the belief that the sample complexity/error bound should depend on the `local complexity' of the class, as is the case in Theorem \ref{thm:main-LugMen}.

\subsection{The main result}
Theorem \ref{thm:Bartl-Men} has some caveats. First, as mentioned previously, the `global' complexity parameter $\lambda_*$ plays an crucial role in the proof. Moreover, the proof relies on convexity, and also on the fact that the loss is the squared one. All these features are used in an essential way: for example, the proof of Theorem \ref{thm:Bartl-Men} exploits homogeneity features of the squared loss (specifically, the homogeneity of the quadratic and multiplier components in the natural decomposition of the excess loss functional---see \cite{BartMen27}). As a result, neither the learning procedure nor the proof extend to other natural loss functions---not even if those have a well-behaved second derivative (e.g., for loss functions like the Huber loss, the logit loss or the logcosh loss). 

\vskip0.3cm

Our goal here is to remove those caveats --- and that calls for a completely different proof and the introduction of a different learning procedure. 

\vskip0.3cm

Recall that a loss function $\ell$ is nonnegative, even, increasing in $\R_+$ and satisfies that $\ell(0)=0$. We also assume that $\ell$ is twice differentiable and its second derivative satisfies that 
$$
\|\ell^{\prime \prime}\|_{L_\infty} \leq M,
$$ 
though as the proof shows, this can be relaxed.
\vskip0.3cm
First, consider triplets involving classes of functions that need not be convex. To that end, we require the following (standard) geometric condition:
\begin{Assumption} \label{ass:convexity-cond}
The risk functional $f \to \E \ell(f(X)-Y)$ attains its infimum on $F$, and that minimizer is unique. Also, setting 
$$
f^* = \mathop{\rm argmin}_{f \in F} \E\ell(f(X)-Y), \ \ \ {\rm and} \ \ \ 
{\cal L}_f = \ell(f(X)-Y)-\ell(f^*(X)-Y),
$$ 
we have that for some $B>0$, 
$$
\|f-f^*\|^2_{L_2} \leq B\E {\cal L}_f \ \ {\rm for \ every} \ f \in F.
$$ 
\end{Assumption}


\begin{Example}
A natural scenario in which all these assumptions can be easily verified is the one from Theorem \ref{thm:main-LugMen} and in Theorem \ref{thm:Bartl-Men}: when the class $F$ is compact and convex and $\ell$ is the squared loss. In that case, $f^*$ exists and is unique, $M=2$ and the convexity condition is satisfied with $B=1$. In fact, even if $F$ is not convex, as long as $Y$ is `far' from the set of functions that have multiple best approximations in $F$ (in the $L_2$ sense), the convexity condition is satisfied with a well-behaved constant. For an accurate statement and proof, see \cite{mendelson2008nonconvex}.  
\end{Example}

The convexity condition is, to a certain extent, necessary. Indeed, it is well known that when faced with certain geometric obstructions, there are no proper learning procedures (i.e., procedures that take values in $F$) with an error decaying faster than $\sim 1/\sqrt{N}$---even if $\ell$ is the squared loss. As a result, the learner must revert to \emph{unrestricted procedures} to have any hope of obtaining fast rates (see, e.g., the presentation in \cite{men2019unrestricted}). Assumption \ref{ass:convexity-cond} is there to exclude such geometric obstructions, and thus cannot be avoided if one wishes to remain in a proper learning framework and have a chance for fast rates.   

\vskip0.3cm
Set $\sigma_\ell = \|\ell^\prime(f^*(X)-Y)\|_{L_2}$. For obvious reasons, in what follows we refer to $\sigma_\ell$ as the \emph{noise level} associated with the triplet $(F,X,Y)$ and the loss $\ell$. 

\vskip0.3cm

We shall make three assumptions on the information the learner has access to: first, just as in Theorem \ref{thm:Bartl-Men}, the existence of a crude distance oracle from Assumption \ref{ass:non-standard-1}. Second, following Theorem \ref{thm:main-LugMen}, information on the noise level --- modified to the fact that the loss function is general:

\begin{Assumption} \label{ass:non-standard-2}
The learner has a-priori information on the noise level of the problem: some $\gamma$ that satisfies $\sigma_\ell \leq \gamma$.
\end{Assumption}

Finally, the norm equivalence assumption from Theorem \ref{thm:main-LugMen} and Theorem \ref{thm:Bartl-Men}, which also has to be slightly modified to fit a more general loss functional:
\begin{Assumption} \label{ass:norm-equivalence-general}
There is a constant $L$ for which, 
\begin{description}
\item{$(1)$} For any $f,h \in F$, $\|f-h\|_{L_4} \leq L\|f-h\|_{L_2}$;
\item{$(2)$} For any $f \in F$, $\|\ell^\prime(f-Y)\|_{L_4} \leq L\|\ell^\prime(f-Y)\|_{L_2}$
\end{description}
\end{Assumption}

Observe that if $\ell$ is the squared loss, Assumption \ref{ass:norm-equivalence-general} coincides with Assumption \ref{ass:norm-equivalence-squared}.

\vskip0.3cm
Thus, our main result concerns triplets $(F,X,Y)$ and a losses $\ell$ that satisfy the convexity condition (Assumption \ref{ass:convexity-cond}) and norm equivalence (Assumption \ref{ass:norm-equivalence-general}). In addition, the learner has some information of the noise level (Assumption \ref{ass:non-standard-2}), and more significantly, just like in Theorem \ref{thm:Bartl-Men}, the learner has access to a distance oracle in $F$ (Assumption \ref{ass:non-standard-1}). 
\begin{Theorem} \label{thm:main}
There are (positive) constants $c,c_0,c_1,c_2$ and $\theta$ that depend on $\kappa_0$, $L$, $M$ and $B$ for which the following holds. Let $F \subset L_2$ be bounded and set $r \geq r_*(\theta,\gamma)$. There is a procedure $\widehat{f} \in F$ that, given the data
${\mathcal D}_N=(X_i,Y_i)_{i=1}^N$, the distance oracle $d$, and the values of $L$, $\kappa_0$, and $\gamma$, satisfies that:
\begin{description}
\item{$(1)$} If $\gamma \geq \lambda_*/2^{2^{cN}}$, then with probability at least
$$
1-\exp\left(-c_0N \min\left\{1,\frac{r^2}{\gamma^2}\right\}\right),
$$

$$
\|\widehat{f}-f^*\|_{L_2} \leq c_1 r \ \ {\rm  and } \ \
\E \left({\cal L}_{\widehat{f}} \, | \, {\mathcal D}_N \right) \leq c_1 r^2.
$$

\item{$(2)$} If $\gamma \leq \lambda_*/2^{2^{cN}}$ then with probability at least $1-\exp\left(-c_0N\right)$ 
$$
\|\widehat{f}-f^*\|_{L_2} \leq c_2 \max\left\{\frac{\lambda_*}{2^{2^{cN}}},r\right\}  \ \ {\rm  and } \ \
\E \left({\cal L}_{\widehat{f}} \, | \, {\mathcal D}_N \right) \leq c_2\left(\max\left\{\frac{\lambda_*}{2^{2^{cN}}},r\right\}\right)^2.
$$
\end{description}
%
%
\end{Theorem}

Thus, the error in Theorem \ref{thm:main} does not scale with the global entropic parameter $\lambda_*$ as in Theorem \ref{thm:Bartl-Men}; if $\lambda_*$ appears, it is in the form of a negligible term of the order $\frac{\lambda_*}{2^{2^{cN}}}$. 

Clearly, case $(1)$ is the typical situation one encounters. At the intuitive level, that is because case $(2)$ is relevant only if $\gamma$---corresponding to an upper bound on the noise level of the problem---, is tiny compared to $\lambda_*$. And recalling that $\lambda_*$ tends to $0$ with $N$,  $\frac{\lambda_*}{2^{2^{cN}}}$ tends to $0$ quickly; thus, unless the problem is de-facto noise-free and one selects $\gamma=0$, case $(1)$ holds for $N$ large enough.  

More accurately, the estimates from \cite{BartMen27} (see Appendix A there), show that if $r_* \lesssim {\rm diam}_{L_2}(F)$, then
$$
\lambda_*(\theta,\gamma) \leq r_*(c^\prime \theta,\gamma) \sqrt{\log \left(\frac{c^{\prime \prime}{\rm diam}_{L_2}(F)}{r_*(c^\prime \theta,\gamma)}\right)}
$$
for absolute constants $c^\prime$ and $c^{\prime \prime}$. Therefore, $\frac{\lambda_*}{2^{2^{cN}}}$ is negligible compared with $r_*$ unless the diameter of $F$ is large relative to $N$.


\vskip0.3cm

A sample complexity version of Theorem \ref{thm:main} can be easily derived from Theorem \ref{thm:main}. We formulate it here only in case $(1)$. 
\begin{Corollary} \label{cor:main-sample-complexity}
Following the assumptions and notation of Theorem \ref{thm:main}, given $\eps$ and $\delta$, let $N_0(\eps)$ be the smallest integer for which $r_*(c_1,\gamma) \leq c_2\sqrt{\eps}$, and set $N_1$ to be the first integer for which $2^{2^{cN}} \geq \lambda_*/\gamma$.  
If
\begin{align}
\label{eq:sample.complexity.N}
N \geq N_0(\eps)+N_1+c_3\left(\frac{\gamma^2}{\eps}+1\right) \log\left(\frac{2}{\delta}\right),
\end{align}
then with probability at least $1-\delta$,
\begin{align}
\label{eq:oose}
\|\widehat{f}-f^*\|_{L_2} \leq  \sqrt{\eps} \ \ {\rm  and } \ \
\E \bigl({\mathcal L}_{\widehat{f}} \,| \,{\mathcal D}_N \bigr) \leq \eps.
\end{align}
\end{Corollary}

Note that unless the noise level parameter $\gamma$ is ridiculously close to $0$, we have that $N_1=0$.

%

\vskip0.3cm

The rest of this note is devoted to the proof of Theorem \ref{thm:main}. 
We will show in the final section that $F$ need not even be bounded, only locally compact. That argument is based on a straightforward reduction to the bounded case, and only requires an additional norm equivalence assumption, that for any $f \in F$, $\|\ell(f-Y)\|_{L_2} \leq L\|\ell(f-Y)\|_{L_1}$.  

\vskip0.3cm

We end this introduction with a word about notation. In what follows, absolute constants are denoted by $c$ or $C$. Their values can change from line to line. We denote $ A \lesssim B$ if there is an absolute constant $c$ such that $A \leq cB$, and $A \lesssim_L B$, if the constant $c$ depends (only) on $L$. In a similar fashion, $A \sim B$ and $A \sim_L B$ mean the analogous two-sided inequalities. 

To ease notation, from here on we write $h$ instead of $h(X)$ and $h-Y$ instead of $h(X)-Y$, and instead of $\E \left({\cal L}_{\widehat{f}} \, | \, {\mathcal D}_N \right)$ we write $\E {\cal L}_{\wht{f}}$.

\section{Proof of Theorem \ref{thm:main}}

Set $\theta$ to be named in what follows and note that for every $r \geq r_*(\theta,\gamma)$,
$$
\E \sup_{h \in (F-F) \cap rD} G_h \leq \E \sup_{h \in {\rm star}(F-F) \cap rD} G_h \leq \theta \sqrt{N} r \min\left\{1,\frac{r}{\gamma}\right\}.
$$

\vskip0.3cm

The first step in the proof of Theorem \ref{thm:main} is to construct a preliminary subset $F_1 \subset F$ that satisfies 
$$
F_1 \subset F \cap \left(f^*+r_ D\right)
$$
for $r_1 \sim_{\kappa_0} \lambda_*$, and for which $f^* \in F_1$. That component is the only place in the construction where a `global' complexity parameter of $F$ (namely, $\lambda_*$) is used. Then, the construction continues inductively: using the given data, the learner identifies a collection of decreasing subsets of $F$, denoted by $F_k$. Each set satisfies that $f^* \in F_k$; that 
$$
F_k \subset F \cap \left(f^*+r_k D\right);
$$
and that for every $f \in F_k$, 
$$
\E {\cal L}_f \leq r_k^2. 
$$

Set $r \geq r_*$, and the process terminates if $r_k \sim r$ (with one caveat, described immediately). The key is to show that for the right choice of $\theta$ and any $k$, if $r_{k} \gtrsim r$ and the process continues, then one may take $r_{k+1} \leq r_{k}/2$. Moreover, given the set $F_k$, the probability with which the construction is valid in the $k+1$ stage is at least 
$$
1-2\exp\left(-cN \min\left\{1,\left(\frac{r_k}{\gamma}\right)^2 \right\}\right).
$$
Hence, as long as $r_k \geq \gamma$ (and recalling that $\gamma$ is known by the learner), the probability estimate for a successful stage is $1-2\exp(-cN)$, and the one caveat regarding termination arises if $r_j \geq \gamma$ for a `long time'---potentially exhausting the probability estimate. In that scenario, set $k=\exp(cN/2)$ and there are two alternatives: either the process terminates naturally because $r_j \sim r$ for some $j \leq k$; or, if the process reaches the $k$ stage and still $r_k \geq \gamma$, then the process also terminates. These two alternatives are described in case $(2)$ of the theorem. The claimed estimate follows because termination for some $j \leq k$ implies that $r_j \sim r$, while termination by reaching the $k$-th stage implies an error $\sim \lambda_*/2^{2^{cN}}$ (recalling that $r_1 \sim_{\kappa_0} \lambda_*$). Either way, the resulting probability estimate is $1-2\exp(-c^\prime N)$, as asserted in case $(2)$ of the theorem. 

The more interesting alternative is if $r_k \gtrsim r$ and $r_j < \gamma$ for some $j \leq k$. Then the process continues until $r_\ell \sim r$, leading to the scenario of case $(1)$. If that happens, the error is $\sim r$ and by summing the probabilities, the estimate holds with probability at least 
$$
1-2\exp\left(-c_1N \min\left\{1,\left(\frac{r_*}{\gamma}\right)^2\right\}\right),
$$
as required. 



\begin{Remark}
It is important to stress the meaning of `to construct' in this context. The claim is not about the existence of a feasible algorithm; in fact, parts of the construction call for the design of (almost) optimal admissible sequences of rather general sets, and that is a notoriously difficult task. What we mean by `constructing' is that the learner has access to enough information---thanks to the given sample and the assumptions---to identify the sets in question.     

\end{Remark}

\subsection{Mean estimation and a preliminary reduction}

Here and in what follows, consider $\eta \geq \exp(-N)$, let $\Phi_\eta$ be an optimal mean estimation procedure that performs with probability at least $1-\eta$. There are many real-valued optimal mean estimation procedures, for example, the \emph{median of means} or the \emph{trimmed mean} (see, e.g., the survey \cite{lugmen2019mean}). 

Here, the specific choice of the optimal real valued procedure is of no importance. All that is required is the following:
\begin{Theorem} \label{thm:optimal-mean}
There is an absolute constant $c$ for which the following holds. For $\eta \geq \exp(-N)$ and any random variable $Z$ with a finite mean and variance, we have that with probability at least $1-\eta$, 
$$
\left| \Phi_\eta(Z)-\E Z \right| \leq c \sigma_Z \sqrt{\frac{\log(1/\eta)}{N}}.
$$
\end{Theorem}

We may assume without loss of generality that $\Phi_\eta$ is symmetric, in the sense that for any random variable $Z$, 
$$
\Phi_\eta(Z)=-\Phi_\eta(-Z).
$$
Indeed, for an arbitrary optimal mean estimation procedure $\phi_{\eta/2}$, put 
$$
\Phi_\eta(Z)=\frac{1}{2}\left(\phi_{\eta/2}(Z)-\phi_{\eta/2}(-Z)\right).
$$

%
%
%

\subsection{The iterative construction}

For the construction, we need to produce a satisfactory preliminary subset $F_1 \subset f^*+r_1D$  (and obviously $F_1$ is chosen through an exclusion process that is performed on the entire class, i.e., $F_0=F$). Then, assuming that we have constructed the set $F_k \subset F \cap (f^*+r_k D)$, we need to show how to construct the next set.  
\vskip0.3cm
The first component in the construction is to exclude functions in $F_{k}$, based on their `noise level'. Here we take advantage of the fact that we have some a-priori information on the noise level of $f^*$ (i.e., the given $\gamma$), and recall that $\|\ell^{\prime \prime}\|_{L_\infty} \leq M$. We separate the preliminary exclusion construction---leading to $F_1$, and the rest of the iterative procedure. 
\begin{Theorem} \label{thm:prelim-cover}
There are constants $c,c^\prime$, $c^{\prime \prime}$ and $\theta_0$ that depend on $\kappa_0$ and $L$, for which the following holds. Set $\theta \leq \theta_0$ and $\eta=\exp(-c N)$. For the preliminary step, let $\rho=\lambda_*/\kappa_0^2$, and for $k \geq 1$ let 
$c^\prime \theta r_k \leq \rho \leq \frac{r_k}{2}$. 

Let $H_{k}$ be a maximal $\kappa_0 \rho$-separated subset of $F_k$ with respect to the distance oracle $d$, and put 
$$
V_k = \left\{ f \in F_k : \Phi_{\eta^2}\left[(\ell^\prime(\pi_{H_k} f -Y))^2\right] \leq 2(\gamma+M\rho)^2 \right\}.
$$

If $r_k \geq r_*$ then with probability at least $1-2\exp(-c^{\prime \prime} N)$ we have that
\begin{description}
\item{$(1)$} $f^* \in V_k$.
\item{$(2)$} For every $f \in V_k$, $\|\ell^\prime(f-Y)\|_{L_2} \leq 5(\gamma+M \rho)$. 
\end{description}
\end{Theorem}

\begin{Remark}
We will show in what follows (see \eqref{eq:r-0-proof}), that the preliminary set $F_1$ satisfies that 
$$
F_1 \subset f_* + c(\kappa_0)\lambda_* D
$$ 
as required in the construction. 
\end{Remark}

The proof of Theorem \ref{thm:prelim-cover} requires some preparation. The information the learner has allows one to construct covers/separated sets with respect to the distance oracle $d$. Let $H_k \subset F_k$ be a maximal $\kappa_0 \rho$-separated subset of $F_k$ with respect to $d$ and set $\pi_H f$ to be a nearest point to $f$ in $H_k$ with respect to $d$. Thus, for any $f \in F_k$,
$$
\kappa_0 d(f,\pi_{H_k} f) \leq \|f-\pi_{H_k} f\|_{L_2} \leq \kappa_0^{-1} d(f,\pi_{H_k} f).
$$
It is evident that $H_k$ is a $\kappa_0 \rho$ cover of $F_k$ with respect to $d$, implying that 
$$
\|f-\pi_{H_k}f\|_{L_2} \leq \rho.
$$
Also, thanks to the separation with respect to $d$ we have that $H_k$ is $\kappa_0^2 \rho$-separated with respect to the $L_2$ distance. Moreover, 
$$
\log |H_k| \leq \log {\cal M}(F_k,\kappa_0^2 \rho D) \leq \log {\cal N}\left(F_k,\frac{\kappa_0^2}{2} \rho D\right), 
$$
and to control $\log |H_k|$ it suffices to estimate $\log {\cal N}\left(F,\frac{\kappa_0^2}{2} \rho D\right)$ for the preliminary step and $\log {\cal N}\left(F_k,\frac{\kappa_0^2}{2} \rho D\right)$ for $k \geq 1$. For reasons that will become clear immediately, the goal is to show that 
$$
\log |H_k| \leq \frac{\alpha N}{L^4}
$$
for an absolute constant $\alpha$ to be specified in what follows (and which the learner is free to choose).  
\vskip0.3cm

For the preliminary exclusion argument---leading to the construction of $F_1$, the proof is straightforward: by the choice of $\rho$ and the definition of $\lambda_*$, 
\begin{equation} \label{eq:F-0-cover}
\log {\cal N}\left(F,\frac{\kappa_0^2}{2} \rho D\right)=\log {\cal N}\left(F,\lambda_* D\right) \leq \theta N \min\left\{1,\frac{\lambda_*^2}{\gamma^2} \right\},
\end{equation}
and therefore, if $\theta \leq \frac{\alpha}{L^4}$, we have that $|H_0| \leq \exp(\alpha N/L^4)$. 
\vskip0.3cm
For $k \geq 1$ the following is evident: 

\begin{Lemma} \label{lemma:cov-trivial-0}
For any constant $\alpha$, there is $c=c(L,\kappa_0,\alpha)$ for which, if $\rho \geq c \theta r_k$ and $r_k \geq r_*$, then $\log |H_k| \leq \alpha N/L^4$.
%
\end{Lemma}

\proof Recall that $F_k \subset F \cap (f^*+r_k D)$ and clearly,  
$$
\left(F \cap \left(f^*+r_k D\right)\right) - f^* = \left(F-f^*\right) \cap r_k D \subset (F-F) \cap r_kD. 
$$
By the shift invariance of the $L_2$ distance, 
\begin{equation} \label{eq:entropy-cond}
\log \mathcal{N}\left(F_k, \frac{\kappa_0^2}{2} \rho D\right) \leq \log \mathcal{N}\left((F-F) \cap r_kD, \frac{\kappa_0^2}{2} \rho D\right).
\end{equation} 
Thanks to Sudakov's inequality (see, e.g., \cite{LeTa91}) and the fact that $r_k \geq r_*$, 
\begin{align*}
& \log \mathcal{N}\left((F-F) \cap r_kD, \frac{\kappa_0^2}{2} \rho D\right) \leq \left( c\frac{\E \sup_{h \in (F-F) \cap r_k D} G_h}{\frac{\kappa_0^2}{2}\rho}\right)^2
\\
\leq & c^\prime N \frac{\theta^2 r_k^2}{\kappa_0^4 \rho^2} \min\left\{1,\frac{r_k^2}{\gamma^2}\right\} \leq c^\prime N \frac{\theta^2 r_k^2}{\kappa_0^4 \rho^2}. 
\end{align*}
Hence, for $\rho \geq c(L,\kappa_0,\alpha) \theta r_k$, it follows that 
$$
\log \mathcal{N}\left(F_k, \frac{\kappa_0^2}{2} \rho D\right) \leq \frac{\alpha}{L^4} N. 
$$

\endproof

Now let $\eta \leq 1/|H_k|$ and apply $\Phi_{\eta^2}$ to each function in the set 
$$
\left\{ \left(\ell^\prime(h-Y)\right)^2 : h \in H_k \right\}. 
$$
Hence, with probability at least $1-\eta$, for any $h \in H_k$,
$$
\left| \Phi_{\eta^2} \left[\left(\ell^\prime(h-Y)\right)^2\right] - \E \left(\ell^\prime(h-Y)\right)^2 \right| \leq c_1 \sqrt{\frac{\log(1/\eta)}{N}} \left(\E \left(\ell^\prime(h-Y)\right)^4\right)^{1/2}.
$$
Using the $L_4-L_2$ norm equivalence, 
$$
\left(\E \left(\ell^\prime(h-Y)\right)^4\right)^{1/4} \leq L \left(\E \left(\ell^\prime(h-Y)\right)^2\right)^{1/2},
$$
implying that if 
\begin{equation} \label{eq:cond-on-eta-1}
c_1 L^2 \left(\frac{\log(1/\eta)}{N}\right)^{1/2} \leq \frac{1}{2}, 
\end{equation}
then on the same event, for every $h \in H_k$
\begin{equation} \label{eq:equiv-noise-est}
\frac{1}{2} \E \left(\ell^\prime(h-Y)\right)^2 \leq \Phi_{\eta^2}\left[\left(\ell^\prime(h-Y)\right)^2\right] \leq \frac{3}{2} \E \left(\ell^\prime(h-Y)\right)^2. 
\end{equation}
The next step is tp choose a valid $\eta$. Firstly, by the general restriction on mean estimation procedures, $\eta$ must satisfies that $\eta^2 \geq \exp(-N)$. Then, by considering \eqref{eq:cond-on-eta-1}, any choice of $\eta \geq \exp(-c_2N/L^4)$ for an absolute constant $c_2$ is a valid one. Therefore, if 
$$
\log |H_k| \leq \frac{c_2}{2L^4} N,
$$
it follows from the previous estimates on $|H_k|$ for $\alpha=c_2/2$, that one can choose a valid $\eta$ if $\theta \leq c_2/2L^4$ and   
\begin{equation} \label{eq:cond-0-on-rho}
c^{\prime \prime}(\kappa_0,L) \theta r_k \leq \rho \leq \frac{r_k}{2}.
\end{equation}

\vskip0.3cm

Next, let us show that $\Phi_{\eta^2}\left[\left(\ell^\prime(\pi_{H_k}f-Y)\right)^2\right]$ is a satisfactory estimator for any $\E (\ell^\prime(f-Y))^2$. To that end, we require (deterministic) control on  
$$
\left|\E \left(\ell^\prime(f-Y)\right)^2 - \E \left(\ell^\prime(\pi_{H_k}f-Y)\right)^2\right|
$$
that holds for any $f \in F_k$. The wanted estimate is based on the next simple observation:
\begin{Lemma} \label{lemma:trivial-est-loss}
For any $f,h \in F_k$,  
$$
\left|\E \left(\ell^\prime(f-Y)\right)^2 - \E \left(\ell^\prime(h-Y)\right)^2\right| \leq M^2\|f-h\|_{L_2}^2 + 2M\|\ell^\prime(h-Y)\|_{L_2}\|f-h\|_{L_2}.  
$$
\end{Lemma}

\proof For any $z,w \in \R$ we have
\begin{align*}
(\ell^\prime)^2(z)-(\ell^\prime)^2(w) = & \left(\ell^\prime(z)-\ell^\prime(w)\right) \cdot \left(\ell^\prime(z)+\ell^\prime(w)\right)
\\
= & \left(\ell^\prime(z)-\ell^\prime(w)\right) \cdot \left(\ell^\prime(z)-\ell^\prime(w)+2\ell^\prime(w)\right)
\\
= & \left(\ell^\prime(z)-\ell^\prime(w)\right)^2 + 2\left(\ell^\prime(z)-\ell^\prime(w)\right)\ell^\prime(w).
\end{align*}
Clearly, 
$$
\left|\ell^\prime(z)-\ell^\prime(w)\right|=\left|\int_w^z \ell^{\prime \prime}(t)dt\right| \leq M |z-w|,  
$$
and therefore, $\left|\left(\ell^\prime(z)-\ell^\prime(w)\right)\ell^\prime(w)\right|\leq M |z-w| |\ell^\prime(w)|$. 

Setting  $z=f-Y$ and $w=h-Y$ and taking expectations concludes the proof. 
\endproof


\vskip0.3cm

\noindent {\bf Proof of Theorem \ref{thm:prelim-cover}.} 
Using the above notation, set a valid $\rho$ and $\theta \leq \theta_0$. Thus, the equivalence \eqref{eq:equiv-noise-est} holds with probability at least $1-2\exp(-cN)$ for a constant $c=c(\kappa_0,L)$. 
 
Recall that for any $f \in H_k$, $\|f-\pi_{H_k} f\|_{L_2} \leq \rho$.  Therefore, by Lemma \ref{lemma:trivial-est-loss},
$$
\left|\E \left(\ell^\prime(f-Y)\right)^2 - \E \left(\ell^\prime(\pi_{H_k}f-Y)\right)^2\right| \leq M^2\rho^2 + 2 M \rho \|\ell^\prime(\pi_{H_k}f-Y)\|_{L_2}.  
$$
Let us show that $f^* \in V_k$. We have that  
$$
\|f^*-\pi_{H_k} f^*\|_{L_2} \leq \rho, \ \ {\rm and} \ \  \|\ell^\prime(f^*-Y)\|_{L_2} = \sigma_\ell \leq \gamma.
$$
Hence, it follows from Lemma \ref{lemma:trivial-est-loss} that 
\begin{align*}
\E \left(\ell^\prime(\pi_{H_k}f^*-Y)\right)^2 \leq & \E \left(\ell^\prime(f^*-Y)\right)^2+  \left(M^2\rho^2 + 2M\rho \|\ell^\prime(f^*-Y)\|_{L_2} \right)
\\
\leq & \gamma^2 + \left(M^2\rho^2 + 2 M \rho \gamma \right) \leq \left(\gamma+ M\rho\right)^2,
\end{align*}
and by the equivalence \eqref{eq:equiv-noise-est},
$$
\Phi_{\eta^2} \left[\left(\ell^\prime(\pi_{H_k}f^*-Y)\right)^2 \right] \leq \frac{3}{2} \E \left(\ell^\prime(\pi_{H_k}f^*-Y)\right)^2 \leq \frac{3}{2}\left(\gamma+ M\rho\right)^2, 
$$
implying that $f^* \in V_k$. 

\vskip0.3cm
Next, set $f \in V_k$ and let us estimate $\|\ell^\prime(f(X)-Y)\|_{L_2}$. As noted previously,  
$$
\E (\ell^\prime(f-Y))^2 \leq \E \left(\ell^\prime(\pi_{H_k}f-Y)\right)^2 + \left(M^2\rho^2 + 2 M \rho \|\ell^\prime(\pi_{H_k}f-Y)\|_{L_2}\right).
$$
By the equivalence \eqref{eq:equiv-noise-est} and the definition of $V_k$, 
$$
\E \left(\ell^\prime(\pi_{H_k}f-Y)\right)^2  \leq 2\Phi_{\eta^2}\left[\left(\ell^\prime\left(\pi_{H_k}f-Y\right)\right)^2\right] \leq 4(\gamma+M\rho)^2 \equiv (*)^2. 
$$
Therefore, 
$$
\E (\ell^\prime(f-Y))^2 \leq (*)^2 + (M^2\rho^2+2M\rho(*)) \leq ((*)+M\rho)^2 \leq 25(\gamma+M\rho)^2,  
$$
completing the proof. 
\endproof



The next component in the construction is a tournament that takes place between elements of $V_k$. To set up the tournament we require facts from the theory of generic chaining. 

\subsection{Admissible sequences and generic chaining} 
In what follows, an admissible sequence of a metric space $(T,d)$ is a collection of partitions $(\mathcal{T}_n)_{n \geq 0}$ of $T$. Each partition $\mathcal{T}_n$ consists of at most $2^{2^n}$ disjoint subsets of $T$ (and $|\mathcal{T}_0|=1$). We may assume that the collection is increasing: for any set $T_{n+1,j} \in \mathcal{T}_{n+1}$ there is (a unique) subset $T_{n,k} \in \mathcal{T}_{n}$ such that $T_{n+1,j} \subset T_{n,k}$. 

For every $k \geq 0$, set 
$$
\gamma_{2,k}(T,d) = \inf_{ \left(\mathcal{T}_n\right)} \sup_{x \in T} \sum_{n \geq k}  2^{n/2}{\rm diam}_d(T_n(x)),
$$
where $T_n(x) \in \mathcal{T}_n$ is the unique subset in the $n$-th partition to which $x$ belongs, and the infimum is taken over all admissible sequences of $T$. 

Denote $\gamma_{2,0}$ by $\gamma_2$, and recall that when $T \subset L_2$ there is a characterization of $\gamma_2(T)$ --- Talagrand's celebrated majorizing measures theorem \cite{MR906527}. For a detailed presentation of generic chaining (including a more modern proof of the majorizing measures theorem), see \cite{talagrand2021upper}. 

\begin{Theorem} \label{thm:MM}
There are absolute constants $c_1$ and $c_2$ for which the following holds. Let $T \subset L_2$ and set $\{G_t : t \in T\}$ to be the gaussian process indexed by $T$ whose covariance is endowed by $L_2$. Then 
$$
c_1 \gamma_2 (T) \leq \E \sup_{t \in T} G_t \leq c_2 \gamma_2(T). 
$$ 
\end{Theorem}

\begin{Remark}
Note that a finite $r$-cover $\{t_1,....\}$ of $T$ endows a partition in a greedy way: $T_1=\{t \in T : d(t,t_1) \leq r\}$; and once those points are removed, the second set in the partition is $T_2=\{t \in T \backslash T_1 : d(t,t_2) \leq r \}$, and so on.   
\end{Remark}

The next standard observation gives more information on $\gamma_{2,k}(T,L_2)$. 

\begin{Lemma} \label{lemma:admissible}
There is an absolute constant $c$ for which the following holds. 
Let $T \subset L_2$ and consider $r>0$. Set $k \geq 0$, let $\mathcal{W}$ be a partition of $T$ endowed by an $r/2$-cover of $T$, and assume that $|\mathcal{W}| \leq 2^{2^k}$. Then there is an admissible sequence $(\mathcal{U}_n)_{n \geq k}$ of $T$, where 
\begin{description}
\item{$(1)$} $\mathcal{U}_k=\mathcal{W}$,  
\item{$(2)$} For every $n \geq k$ and every $U \in \mathcal{U}_n$, ${\rm diam}_{L_2}(U) \leq r$.  
\item{$(3)$} For every $t \in T$,
$$
\sum_{n \geq k+1} 2^{n/2}{\rm diam}_{L_2}(U_n(t)) \leq c\E \sup_{x \in (T-T) \cap rD} G_x.
$$
\end{description}
\end{Lemma}

\proof
Set $\mathcal{W}=\left\{W_{j} : j \leq 2^{2^{k}}\right\}$ and choose a point $x_j$ in each one of the sets $W_{j}$. Thus, for every $w \in W_{j}$,
$$
\|w-x_j\|_{L_2} \leq {\rm diam}_{L_2}(W_{j}) \leq r.
$$ 
Next, for every set $W_{j}$ and $n \geq 0$, let $\left(\mathcal{A}_{n,j}\right)_{n \geq 0}$ be an almost optimal admissible sequence of $W_{j}$ with respect to the $L_2$ distance. By the majorizing measures theorem, there is an absolute constant $c$ such that for any $W_{j}$,
$$
\sup_{w \in W_{j}} \sum_{n \geq 0} 2^{n/2} {\rm diam}_{L_2}(A_{n,j}(w)) \leq c \E \sup_{w \in W_{j}} G_{w},
$$
where as always, $A_{n,j}(w)$ is the unique element of the partition $\mathcal{A}_{n,j}$ to which $w$ belongs. 

Clearly, 
$$
\E \sup_{w \in W_{j}} G_{w} = \E \sup_{w \in W_{j}} \left(G_w - G_{x_j}\right) = \E \sup_{w \in W_{j}} G_{w-x_j},
$$
and $w-x_j \in (W_{j} - W_{j}) \cap r D \subset (T-T) \cap r D$. Thus,   
$$
\sup_{w \in W_{j}} \sum_{n \geq 0} 2^{n/2} {\rm diam}_{L_2}(A_{n,j}(w)) \leq c \E \sup_{h \in (T-T) \cap r D} G_{h}.
$$
To define an admissible sequence $(\mathcal{U}_n)_{n \geq k}$ of $T$, first set $\mathcal{U}_k = \mathcal{W}$. Consider $n \geq k+1$ and put 
$$
\mathcal{U}_n = \left\{ W_{j} \cap A \ : \ W_{j} \in \mathcal{W}, \ A \in \mathcal{A}_{n-1,j} \right\}. 
$$
Thus, each $\mathcal{U}_n$ is a partition of $T$ and 
$$
|\mathcal{U}_n| \leq 2^{2^k} \cdot 2^{2^{n-1}} \leq 2^{2^n}. 
$$
Moreover,  
\begin{align*}
& \sup_{t \in T} \sum_{n \geq k+1} 2^{n/2} {\rm diam}_{L_2}(U_n(t)) \leq \max_{j \leq 2^{2^k}} \sup_{w \in W_{j}} \sum_{n \geq k+1} 2^{n/2} {\rm diam}_{L_2}(U_n(w)),
\\
\leq & \max_{j \leq 2^{2^k}} \sup_{w \in W_{j}} \sum_{n \geq k+1} 2^{n/2} {\rm diam}_{L_2}(A_{n,j}(w))
\\
\leq & c \max_{j \leq 2^{2^k}} \E \sup_{h \in (T-T) \cap r D} G_{h} = c \E \sup_{h \in (T-T) \cap r D} G_{h}.
\end{align*} 

\endproof

Now, let us return to the set $V_k$ that we have constructed. Set $n_0$ for which $2^{n_0} < N$, and consider the admissible sequence $(\mathcal{U}_n)_{n \geq n_0-1}$ obtained from Lemma \ref{lemma:admissible} applied to the set $V_k$.  
\begin{Remark}
To construct such an admissible sequence, recall that the learner has access to the distance oracle $d$, which means there is enough information to construct optimal admissible sequences in the sense of $\gamma_{2,j}(H,d)$---for any subset $H \subset F$. Thanks to the equivalence between $d$ and the $L_2$ norm, an optimal admissible sequence with respect to $d$ satisfies that 
$$
\sup_{x \in H} \sum_{n \geq j} 2^{n/2}{\rm diam}_d(A_n(x)) \leq \kappa_0^{-1} \gamma_{2,j}(H,L_2). 
$$
As a result, one can construct admissible sequences that are `optimal' in that sense with respect to the $L_2$ metric. In what follows we shall refer to such admissible sequences as optimal, although they are not truly optimal.
\end{Remark}  
\vskip0.3cm
Observe that if the covering number of $V_k$ with respect to $d$ at scale $\kappa_0\frac{\rho}{2}$ satisfies  
\begin{equation} \label{eq:entropy-cond-admis-1}
\log \mathcal{N}\left(V_k, \kappa_0\frac{\rho}{2}, d\right) \leq 2^{n_0-1},
\end{equation}
then 
$$
\log \mathcal{N}\left(V_k, \frac{\rho}{2}D\right) \leq 2^{n_0-1}.
$$
Hence, an admissible sequence constructed following Lemma \ref{lemma:admissible} with the aid of the distance oracle, satisfies that for every $n \geq n_0-1$ and every $U \in \mathcal{U}_n$, ${\rm diam}_{L_2}(U) \leq \rho$. Moreover, for every $v \in V_k$,
\begin{equation} \label{eq:V-k-admissible}
\sum_{n \geq n_0} 2^{n/2}{\rm diam}_{L_2}(U_n(v)) \leq c\E \sup_{x \in (F-F) \cap \rho D} G_x,
\end{equation}
for a constant $c$ that depends on $\kappa_0$. 

Recall that  
$$
\log \mathcal{N}\left(V_k, \frac{\kappa_0}{2} \rho, d\right) \leq \log \mathcal{N}\left( F_k, \frac{\kappa_0^2}{2}\rho D\right)\leq \log \mathcal{N}\left((F-F) \cap r_kD, \frac{\kappa_0^2}{2}\rho D\right), 
$$
and in particular, to ensure that \eqref{eq:entropy-cond-admis-1} holds it suffices in the preliminary exclusion step that
\begin{equation} \label{eq:V-k-local-covering-cond-0}
\log \mathcal{N}\left(F, \frac{\kappa_0^2}{2}\rho D\right) \leq 2^{n_0-1},
\end{equation}
or, for $k \geq 1$, that 
\begin{equation} \label{eq:V-k-local-covering-cond}
\log \mathcal{N}\left((F-F) \cap r_kD, \frac{\kappa_0^2}{2}\rho D\right) \leq 2^{n_0-1}.
\end{equation}
The proof of \eqref{eq:V-k-local-covering-cond} follows the argument used in Lemma \ref{lemma:cov-trivial-0} and is omitted.

\vskip0.3cm
Next, set $n_1 \geq n_0$ that satisfies $2^{n_1}=N$. Consider the admissible sequence of $V_k$ from Lemma \ref{lemma:admissible}, and choose for any $n \geq n_0$ and $U \in \mathcal{U}_n$ some point $x \in U$. For $v \in V_k$ put $\pi_n v$ to be the point that was chosen in the set $U_n(v)$. 
\begin{Lemma} \label{lemma:end-of-chain-L-2}
If $\rho \geq r_*$, then for any $v \in V_k$,
$$
\|v-\pi_{n_1} v\|_{L_2} \leq c \theta \min\left\{\rho,\frac{\rho^2}{\gamma}\right\},
$$
where $c$ is an absolute constant. 
\end{Lemma}

\proof Using features of the admissible sequence of $V_k$ constructed in Lemma \ref{lemma:admissible}, the fact that $n_1 \geq n_0$ and \eqref{eq:V-k-admissible},
\begin{equation*}
\|v-\pi_{n_1}v\| \leq 2^{-n_1/2} \sup_{v \in V_k} \sum_{n \geq n_1} 2^{n/2}{\rm diam}(U_n(v))
\leq \frac{c}{\sqrt{N}} \E \sup_{h \in (F-F) \cap \rho D} G_h,
\end{equation*}
for an absolute constant $c$. If $\rho \geq r_*$ then 
$$
\E \sup_{h \in (F-F) \cap \rho D} G_h \leq \theta \sqrt{N} \rho \min\left\{1,\frac{\rho}{\gamma}\right\},
$$
and the wanted estimate follows.
\endproof


\subsection{Estimating means in $V_k$}
Next, we shall approximate each $\ell(v-Y)$ using a chain constructed according to the admissible sequence $(\mathcal{U}_n)_{n \geq n_0}$:
\begin{equation*}
\ell(v-Y) = \left(\ell(v-Y) - \ell(\pi_{n_1}v-Y)\right) 
\\
+ \sum_{n=n_0}^{n_1-1} \left(\ell(\pi_{n+1} v-Y) - \ell(\pi_{n}v-Y)\right) + \ell(\pi_{n_0}v-Y). 
\end{equation*}
As always, the number of links in the $n$-th stage is at most $2^{2^{n}} \cdot 2^{2^{n+1}} \leq 2^{2^{n+2}}$. Set $\Phi_{n}$ to be a (symmetric) mean estimation procedure that performs with confidence $2^{-2^{n+3}}$, and define a mean estimation procedure for each  
$$
\ell(\pi_{n_1}w-Y)-\ell(\pi_{n_1}v-Y)
$$
by setting
\begin{align*}
\Phi(w,v) = & \sum_{n=n_0}^{n_1-1} \Phi_n \left[\ell(\pi_{n+1} w-Y) - \ell(\pi_{n}w-Y)\right] 
\\
+ & \Phi_{n_0} \left[\ell(\pi_{n_0} w-Y) - \ell(\pi_{n_0}v-Y)\right] 
\\
- & \sum_{n=n_0}^{n_1-1} \Phi_n \left[\ell(\pi_{n+1} v-Y) - \ell(\pi_{n}v-Y)\right).
\end{align*}

The main estimate in the construction is the following:
\begin{Theorem} \label{thm:main-mean-est}
There is an absolute constant $c$ and a constant $c_1(\kappa_0,L)$ for which the following holds. If $\rho \geq r_*$, $\beta>1$ and
\begin{equation} \label{eq:V-k-local-covering-cond-in-thm}
\log \mathcal{N}\left((F-F) \cap r_kD, \frac{\kappa_0^2}{2}\rho D\right) \leq \beta \theta^2 N \min\left\{1,\frac{\rho^2}{\gamma^2}\right\},
\end{equation}
then with probability at least 
$$
1-2\exp\left(-c\beta\theta^2 N \min\left\{1,\frac{\rho^2}{\gamma^2}\right\}\right) 
$$
for any $w,v \in V_k$, 
\begin{equation} \label{eq:basis-est-1}
\left| \Phi(w,v) - \E\left(\ell(w(X)-Y)-\ell(v(X)-Y)\right) \right| \leq c_1\sqrt{\beta}(1+M)\theta\left(\|v-w\|_{L_2}^2+\rho^2\right).
\end{equation}
Moreover, the same assertion holds if 
\begin{equation} \label{eq:V-k-local-covering-cond-in-thm-0}
\log \mathcal{N}\left(V_k, \frac{\kappa_0^2}{2}\rho D\right) \leq \beta \theta^2 N \min\left\{1,\frac{\rho^2}{\gamma^2}\right\}.
\end{equation}

\end{Theorem}

\begin{Remark}
The condition in \eqref{eq:V-k-local-covering-cond-in-thm-0} is there to deal with the preliminary exclusion step, while \eqref{eq:V-k-local-covering-cond-in-thm} covers the construction for $k \geq 1$.
\end{Remark}

The following is an immediate outcome of Theorem \ref{thm:main-mean-est}. 

\begin{Corollary} \label{cor:main-mean estimate}
There is a constant $c_0$ that depends on $\kappa_0$ and constants $c_1,c_2$ that depend on $\kappa_0$ and $L$ for which the following holds. For the preliminary step ($k=0$) set $\rho=\lambda_*/\kappa_0^2$. For $k \geq 1$, put 
$$
c_1 \theta r_k \leq \rho \leq r_k/2
$$
as in Theorem \ref{thm:prelim-cover}. Then with probability at least 
$$
1-2\exp\left(-c_0 \theta^2 N \min\left\{1,\frac{r_k^2}{\gamma^2}\right\}\right), 
$$
we have that for every $w,v \in V_k$,
\begin{equation} \label{eq:basis-est-2}
\left| \Phi(w,v) - \E\left(\ell(w(X)-Y)-\ell(v(X)-Y)\right) \right| \leq c_2(1+M) \theta\left(\|v-w\|_{L_2}^2+\rho^2\right).
\end{equation}

\end{Corollary}

\proof The proof follows once we verify \eqref{eq:V-k-local-covering-cond-in-thm-0} (for $k=0$) and \eqref{eq:V-k-local-covering-cond-in-thm} (for $k \geq 1$) and identify the constant $\beta$ in each case. Observe that by Theorem \ref{thm:prelim-cover}, the $\rho$ that is specified is a valid choice. 

First, consider the case $k=0$. By \eqref{eq:F-0-cover},
$$
\log \mathcal{N}\left(V_k, \frac{\kappa_0^2}{2}\rho D\right) \leq \log \mathcal{N}\left(F, \frac{\kappa_0^2}{2}\rho D\right) \leq \theta N \min\left\{1,\frac{\rho^2}{\gamma^2}\right\}.
$$
The wanted estimate holds thanks to Theorem \ref{thm:main-mean-est} for $\beta=1$. 

Next, for $k \geq 1$, set $\rho = \xi r_k$, and let $\nu = \frac{\kappa_0^2\xi}{2}$. By Sudakov's inequality and that fact that $r_k \geq r_*$, 
\begin{align*}
\log^{1/2} \mathcal{N}\left((F-F) \cap r_kD, \nu r_k D\right) \leq & c \frac{\E \sup_{h \in (F-F) \cap r_kD} G_h }{\nu r_k} 
\\
\leq & \frac{c}{\nu r_k} \cdot \theta \sqrt{N} r_k \min\left\{1, \frac{r_k}{\gamma}\right\}
\\
\leq & \frac{c\theta}{\nu \xi} \min\left\{1,\frac{\rho}{\gamma}\right\}.
\end{align*}
Hence, \eqref{eq:V-k-local-covering-cond-in-thm} holds if $\beta \gtrsim (\nu \xi)^{-1} \sim 1/\kappa_0^2$.  

\endproof

\subsection{Proof of Theorem \ref{thm:main-mean-est}}


The first component in the proof is deterministic: showing that for each $v \in V_k$, $\E \ell(v-Y)$ is close to $\E\ell(\pi_{n_1}v-Y)$. 
\begin{Lemma} \label{lemma:end-chaim-approx}
We have that 
$$
\left|\E \ell(v-Y)-\E\ell(\pi_{n_1}v-Y)\right| \leq 6\left(\gamma+M\rho\right)\|v-\pi_{n_1}v\|_{L_2}, 
$$
and if $\rho \geq r^*$ then
$$
\left|\E \ell(v(X)-Y)-\E\ell(\pi_{n_1}v(X)-Y)\right| \leq c \theta (1+M)\rho^2 
$$
for an absolute constant $c$. 
\end{Lemma}

\proof By Theorem \ref{thm:prelim-cover}, for any $v \in V_k$ (and since $\pi_{n_1}v \in V_k$ as well), 
$$
\| \ell^\prime(\pi_{n_1}v-Y) \|_{L_2} \leq 5 \left(\gamma+M\rho\right).
$$
Therefore, using Taylor's expansion, 
\begin{align*}
\left|\E \ell(v-Y)-\E\ell(\pi_{n_1}v-Y)\right| \leq & \E \left| \ell^\prime(\pi_{n_1}v(X)-Y) \cdot (v-\pi_{n_1}v) \right| + \frac{M}{2}\|v-\pi_{n_1}v\|_{L_2}^2
\\
\leq & \| \ell^\prime(\pi_{n_1}v-Y) \|_{L_2} \|v-\pi_{n_1}v\|_{L_2} + \frac{M}{2}\|v-\pi_{n_1}v\|_{L_2}^2 
\\
\leq &  5\left(\gamma+M\rho\right) \|v-\pi_{n_1}v\|_{L_2} + \frac{M}{2}\|v-\pi_{n_1}v\|_{L_2}^2 
\\
\leq & 6 \left(\gamma+M\rho\right) \|v-\pi_{n_1}v\|_{L_2}. 
\end{align*}
where we have used that $\pi_{n_1}v \in U_{n_1}(v)$, and that ${\rm diam}_{L_2}(U_{n_1}(v)) \leq \rho$. 

For the second part, by Lemma \ref{lemma:end-of-chain-L-2}, 
$$
\left\|v-\pi_{n_1}v\right\|_{L_2} \leq c\theta \min\left\{\rho,\frac{\rho^2}{\gamma}\right\},
$$
and the wanted estimate follows from the first part. 

\endproof

Next, one has to control the errors accumulated in the mean estimation process that took place along a chain. That requires two preliminary estimates. 

\begin{Lemma} \label{lemma:error-est-mean-single}
There is a constant $c$ that depends on $L$ for which, for any $v,u \in V_k$ 
$$
\|\ell(v-Y) - \ell(u-Y)\|_{L_2} \leq c\left(\gamma+M\rho\right)\|u-v\|_{L_2}+M\|u-v\|_{L_2}^2.
$$
In particular, if $\|u-v\|_{L_2} \leq \rho$ then 
$$
\|\ell(v-Y) - \ell(u-Y)\|_{L_2}^2 \leq (c+1)\left(\gamma+M\rho\right)\|u-v\|_{L_2}.
$$
\end{Lemma}

\proof Using Taylor's expansion once again,
$$
\E \left(\ell(v-Y)-\ell(u-Y)\right)^2 \lesssim \E \left( \left(\ell^\prime(u-Y)\right)^2 \cdot (v-u)^2\right)  + M^2 \E(u-v)^4(X),
$$
and thanks to the $L_4-L_2$ norm equivalence and the fact that $u \in V_k$, 
$$
\E \left( \left(\ell^\prime(u-Y)\right)^2 \cdot (v-u)^2\right) \lesssim L^2 \|\ell^\prime(u-Y)\|_{L_2}^2 \|u-v\|_{L_2}^2 \leq cL^2\left(\gamma+M\rho\right)^2\|u-v\|_{L_2}^2
$$
for an absolute constant $c$. 

Using the $L_4-L_2$ norm equivalence again, $\left(\E(u-v)^4\right)^{1/2} \leq L^2\|u-v\|_{L_2}^2$,  and therefore,
$$
\|\ell(v(X)-Y) - \ell(u(X)-Y)\|_{L_2} \leq c(L)\left(\left(\gamma+M\rho\right)\|u-v\|_{L_2}+M\|u-v\|_{L_2}^2\right),
$$
as claimed.

The second part follows immediately from the first one. 
\endproof

Thanks to Lemma \ref{lemma:error-est-mean-single}, the following is an estimate the error incurred from the mean estimation procedure at a fixed `level' of each chain.  
\begin{Lemma} \label{Lemma:error-mean-n-stage}
There is an absolute constant $c_0$ and a constant $c_1$ that depends on $L$ for which, with probability at least $1-2\exp\left(-c_02^n\right)$, for any $v \in V_k$,
\begin{align*}
& \left| \Phi_n \left[\ell(\pi_{n+1} v-Y) - \ell(\pi_{n}v-Y)\right] - \E \left(\ell(\pi_{n+1} v-Y) - \ell(\pi_{n}v-Y)\right)\right| 
\\
\leq & c_1(\gamma+M\rho) \cdot \frac{2^{n/2}}{\sqrt{N}} \|\pi_{n+1} v-\pi_{n} v\|_{L_2}. 
\end{align*}
\end{Lemma}

\proof Recall that $\Phi_n$ is a mean estimation procedure that performs with probability $1-2^{-2^{n+3}}$. Hence, for every  
fixed $v \in V_k$, with probability $1-2^{-2^{n+3}}$, 
\begin{align*}
& \left| \Phi_n \left[\ell(\pi_{n+1} v-Y) - \ell(\pi_{n}v-Y)\right] - \E \left(\ell(\pi_{n+1} v-Y) - \ell(\pi_{n}v-Y)\right)\right| 
\\
\leq & c \sqrt{\frac{2^{n/2}}{N}} \|\ell(\pi_{n+1} v-Y) - \ell(\pi_{n}v-Y)\|_{L_2}. 
\end{align*}
for an absolute constant $c$. By Lemma \ref{lemma:error-est-mean-single}, and using that $\|\pi_{n+1} v-\pi_{n} v\|_{L_2} \leq \rho$, 
$$
\|\ell(\pi_{n+1} v(X)-Y) - \ell(\pi_{n}v(X)-Y)\|_{L_2} \leq c(L) \left(\gamma+M\rho\right)\|\pi_{n+1} v-\pi_{n} v\|_{L_2},
$$
as claimed.
\endproof

\begin{Corollary} \label{cor-error-mean-estimation}
There is an absolute constant $c$ and a constant $c_1$ that depends on $L$ for which, with probability at least $1-2\exp\left(-c2^{n_0}\right)$,  
\begin{equation} \label{eq:est-chaining-2}
\left| \sum_{n=n_0}^{n_1-1} \Phi_n \left[\ell(\pi_{n+1} v-Y) -  \ell(\pi_{n}v-Y)\right]-  \E \left(\ell(\pi_{n_1} v-Y) - \ell(\pi_{n_0}v-Y)\right) \right| 
\leq c_1(1+M)\theta \rho^2. 
\end{equation}
\end{Corollary}

\proof Summing the errors that have accumulated following the application of the mean estimation procedures $\Phi_n$ to the links for $n_0 \leq n \leq n_1$, it follows that with probability at least 
$$
1-2\sum_{n \geq n_0} \exp\left(-c_02^n\right) \leq 1-2\exp\left(-c_12^{n_0}\right), 
$$
for any $v \in V_k$, 
\begin{align*} \label{eq:est-chaining-1}
(*)= & \left| \sum_{n=n_0}^{n_1-1} \left[\Phi_n \left(\ell(\pi_{n+1} v-Y) - \ell(\pi_{n}v-Y)\right)\right] 
-  \E \left(\ell(\pi_{n_1} v-Y) - \ell(\pi_{n_0}v-Y)\right)\right| \nonumber
\\
\lesssim_{L} & (\gamma+M\rho) \cdot \frac{1}{\sqrt{N}} \sum_{n=n_0}^{n_1-1}2^{n/2} \|\pi_{n+1} v-\pi_{n} v\|_{L_2}.
\end{align*}

By the monotonicity of the admissible sequence it is evident that $\pi_{n+1}v \in U_{n+1}(v) \subset U_n(v)$, and therefore,
$$
\|\pi_{n+1} v-\pi_{n} v\|_{L_2} \leq {\rm diam}_{L_2}(U_n(v)).
$$
Hence, for any $v \in V_k$, 
$$
\sum_{n=n_0}^{n_1-1}2^{n/2} \|\pi_{n+1} v-\pi_{n} v\|_{L_2} \leq \sum_{n=n_0}^{n_1-1}2^{n/2} {\rm diam}_{L_2}(U_n(v)) \leq c_1\E \sup_{h \in (F-F) \cap \rho D} G_h,
$$
where the last inequality follows from the construction of the admissible sequence $(\mathcal{U}_n)_{n \geq n_0}$.

Finally, if $\rho \geq r_*$ we have that  
$$
\E \sup_{h \in (F-F) \cap \rho D} G_h \leq \theta \sqrt{N} \min\left\{\rho,\frac{\rho^2}{\gamma}\right\},
$$
and in particular,  
\begin{equation} \label{eq:est-chaining-1a}
(*) \lesssim_{L} (\gamma+M\rho)  \cdot \theta \rho \min\left\{1,\frac{\rho}{\gamma}\right\}.
\end{equation}

\endproof

The last component we require to complete the proof of Theorem \ref{thm:main-mean-est} is an estimate on the error of a mean estimation procedure for the `end points' of each chain --- namely, 
$$
\E \left(\ell(\pi_{n_0}w-Y)-\ell(\pi_{n_0}v-Y)\right). 
$$

\begin{Lemma} \label{lemma:end-chain}
There are constants $c_0$ that depends on $\kappa_0$ and $c_1$ that depends of $\kappa_0$ and $L$ for which the following holds. 
Let $\beta \geq 1$ and set 
\begin{equation} \label{eq:cond-on-n-0}
2^{n_0} = \beta \theta^2 N \min\left\{1,\frac{\rho^2}{\gamma^2}\right\}.
\end{equation}
Then with probability at least $1-2^{-c_02^{n_0}}$, for every $w,v \in V_k$,  
\begin{align*}
& \left| \Phi_{n_0} \left[\ell(\pi_{n_0}w-Y)-\ell(\pi_{n_0}v-Y)\right] - \E \left(\ell(\pi_{n_0}w-Y)-\ell(\pi_{n_0}v-Y)\right) \right| 
\\
\leq & c_1 \sqrt{\beta} (M+1)\theta \max\left\{\rho^2,\|v-w\|_{L_2}^2\right\}.
\end{align*}
\end{Lemma}

\proof
The cardinality of the set of all possible pairs $(\pi_{n_0}w,\pi_{n_0}v)$ is at most $2^{2^{n_0+1}}$, and by considering $\Phi_{n_0}$, we have that with probability at least $1-2^{-2^{n_0+2}}$, for every $v,w \in \mathcal{U}_{n_0}$, 
\begin{align*}
(*) = & \left| \Phi_{n_0} \left[\ell(\pi_{n_0}w-Y)-\ell(\pi_{n_0}v-Y)\right] - \E \left(\ell(\pi_{n_0}w-Y)-\ell(\pi_{n_0}v-Y)\right) \right| 
\\
\leq & c \frac{2^{n_0/2}}{\sqrt{N}} \|\ell(\pi_{n_0}w-Y)-\ell(\pi_{n_0}v-Y)\|_{L_2} 
\\
\lesssim_{L} &  \frac{2^{n_0/2}}{\sqrt{N}} \left(\left(\gamma+M\rho\right)\|\pi_{n_0}w-\pi_{n_0}v\|_{L_2}+M\|\pi_{n_0}w-\pi_{n_0}v\|_{L_2}^2\right),
\end{align*}
where the last inequality follows from Lemma \ref{lemma:error-est-mean-single}. Moreover, using that for any $U \in \mathcal{U}_{n_0}$, ${\rm diam}_{L_2}(U) \leq \rho$,   
$$
\|\pi_{n_0}w-\pi_{n_0}v\|_{L_2} \leq \|v-w\|_{L_2} + \|v-\pi_{n_0}v\|_{L_2} + \|w-\pi_{n_0}w\|_{L_2} \leq  \|w-v\|_{L_2} + 2\rho.
$$
Therefore, 
\begin{equation*}
(*) \lesssim_{L} \frac{2^{n_0/2}}{\sqrt{N}} \left(\gamma+M\left(\|w-v\|_{L_2}+\rho\right)\right) \cdot \left(\|w-v\|_{L_2}+\rho\right). 
\end{equation*}


%

Set $n_0 \leq n_1$ to satisfy that
\begin{equation} \label{eq:cond-on-theta-1}
2^{n_0} = \beta \theta^2 N \min\left\{1,\frac{\rho^2}{\gamma^2}\right\}.
\end{equation} 
and thus the assumptions in Theorem \ref{thm:main-mean-est} imply that  
 \begin{equation} \label{eq:entropy-cond-2}
\log \mathcal{N}\left((F-F) \cap r_kD, \frac{\kappa_0^2}{2} \rho D\right) \leq 2^{n_0-1},
\end{equation}
or that
\begin{equation} \label{eq:V-k-local-covering-cond-in-thm-0-0}
\log \mathcal{N}\left(V_k, \frac{\kappa_0^2}{2}\rho D\right) \leq 2^{n_0-1}.
\end{equation}


And, with the choice of $n_0$, it follows from Theorem \ref{thm:main-mean-est} that with probability at least 
$$
1-2^{-2^{n_0+1}}=1-2\exp\left(c\beta \theta^2 N \min\left\{1,\frac{\rho^2}{\gamma^2}\right\}\right),
$$
we have that for any $w,v \in V_k$, 
\begin{align} \label{eq:est-error-centres}
& \left| \Phi_{n_0} \left[\ell(\pi_{n_0}v-Y)-\ell(\pi_{n_0}w-Y)\right] - \left(\ell(\pi_{n_0}v-Y)-\ell(\pi_{n_0}w-Y)\right) \right| \nonumber 
\\
\leq & c(L,\kappa_0)\sqrt{\beta} (M+1)\theta \max\left\{\rho^2,\|v-w\|_{L_2}^2\right\}.
\end{align}  
\endproof

With this estimate the proof of Theorem \ref{thm:main-mean-est} is completed.
\endproof

%

%

\subsection{The tournament}
Before we define the tournament in the set $V_k$, it is instructive to explore the behaviour of the estimate from Theorem \ref{thm:main-mean-est} when $v=f^*$. On the one hand, by the convexity condition, and setting as always ${\cal L}_w=\ell(w-Y) - \ell(f^*-Y) $, we have that 
$$
\E {\cal L}_w \geq \frac{1}{B} \|w-f^*\|_{L_2}^2.
$$
On the other hand, on the high probability event from Corollary \ref{cor:main-mean estimate}, for any $w \in V_k$ (and recalling that $f^* \in V_k$), 
$$
\left|\Phi(w,f^*) - \E {\cal L}_w \right| \leq c(\kappa_0,L)(M+1) \theta \max \left\{ \rho^2,\|w-f^*\|_{L_2}^2 \right\}. 
$$
Therefore, if $d(w,f^*) \geq \kappa_0^{-1} \rho$, it follows that $\|w-f^*\|_{L_2} \geq \rho$ and 
\begin{equation} \label{eq:tour-f-*}
\Phi(w,f^*) \geq \E {\cal L}_w - c(M+1)\theta \|w-f^*\|_{L_2}^2 \geq \left(\frac{1}{B} - c(M+1)\theta\right) \|w-f^*\|_{L_2}^2 > 0,
\end{equation}
provided that 
\begin{equation} \label{eq:cond-on-theta-a}
\theta \leq \frac{1}{c(M+1)} \cdot \frac{1}{2B}.
\end{equation}
In the other case, i.e., if $d(w,f^*) < \kappa_0^{-1} \rho$, then $\|w-f^*\|_{L_2} \leq \kappa_0^{-2} \rho$. Using that $\E {\cal L}_w \geq 0$, 
$$
\Phi(w,f^*) \geq -\kappa_0^{-2}c(M+1) \theta \rho^2. 
$$
Hence, for a choice of $\theta \leq \theta_0$ that satisfies \eqref{eq:cond-on-theta-a},
$$
\Phi(w,f^*) \geq -\frac{\rho^2}{2B\kappa_0^2}.
$$

Thanks to the behaviour of $\Phi(\cdot,f^*)$, one can define the following tournament on the set $V_k$:
\begin{Definition} \label{def:tournament}
The outcome of the home match in which $v$ `hosts' $w$, is determined by $\Phi(w,v)$: $v$ wins the match if 
\begin{align*}
\Phi(w,v) >&  0 &  {\rm when} \ \ d(w,v) \geq \kappa_0^{-1} \rho,
\\ 
\\
\Phi(w,v) \geq & -\frac{\rho^2}{2B\kappa_0^2}  &  {\rm when} \ \ d(w,v) < \kappa_0^{-1} \rho.
\end{align*}
The set of winners of the tournament is 
$$
\left\{ v \in V_k : \ v \ {\rm \ wins \ all \ of \ its \ home \ matches } \right\}.
$$ 
\end{Definition}

As noted previously, on the event from Corollary \ref{cor:main-mean estimate}, $f^*$ wins all of its home matches; hence, $f^*$ is a tournament winner.   

Now consider any other winner $w$. Observe that as a winner, $w$ must have won its home match against $f^*$; hence, if $d(w,f^*) \geq \kappa_0^{-1} \rho$ then $\Phi(f^*,w) > 0$. However, by the symmetry of $\Phi$, we have that $\Phi(w,f^*) < 0$, which contradicts \eqref{eq:tour-f-*} --- namely that $\Phi(w,f^*) >0$. 

Therefore, if $w$ is a tournament winner then $d(w,f^*) \leq \kappa_0^{-1} \rho$, implying that 
\begin{equation} \label{eq:radius-F-k+1}
\|w-f^*\|_{L_2} \leq \kappa_0^{-2}\rho. 
\end{equation}
Moreover, in that case, $\Phi(f^*,w) \geq -\frac{\rho^2}{2B\kappa_0^2} $ and by the symmetry of $\Phi$ used again,
$$
\Phi(w,f^*) \leq \frac{\rho^2}{2B\kappa_0^2} .
$$
Finally, using the estimate from Corollary \ref{cor:main-mean estimate}, and considering, as in \eqref{eq:cond-on-theta-a},
$\theta \leq \frac{1}{c(M+1)} \cdot \frac{1}{2B}$, 
\begin{equation*}
\E {\cal L}_{w} \leq \Phi(w,f^*)+c(\kappa_0,L)(M+1) \theta \max \left\{ \rho^2,\|w-f^*\|_{L_2}^2 \right\} \leq c^\prime \frac{\rho^2}{B\kappa_0^2} 
\end{equation*}
for an absolute constant $c^\prime$. 

Hence, if $r_k \geq r_*$ then for any winner $w$ we have that
$$
\|w-f^*\|_{L_2} \leq \kappa_0^{-2} \rho \ \ {\rm and} \ \ \E{\cal L}_w \leq c\frac{\rho^2}{B \kappa_0^2} 
$$
for an absolute constant $c \geq 1$. 

Now we can define the preliminary set $F_1$ from which the iterative procedure starts. Recall that for $k=0$ we have that $\rho=\lambda_*/\kappa_0^2$. Let $F_1$ be the set of winners following the tournament in $V_0$, which, in turn, was selected from the entire class $F$. It follows that with the choice of 
\begin{equation} \label{eq:r-0-proof}
F_1 \subset f^*+c(\kappa_0)\lambda_* D,
\end{equation}
as required for the preliminary exclusion argument.  

For $k \geq 1$, we define $F_{k+1}$ as the set of winners in the tournament that takes place in $V_k$. One may set $r_{k+1} = c^\prime(\kappa_0,B)\rho$, and to ensure that $r_{k+1} \leq r_k/2$ is suffices that 
$$
c^\prime\rho \leq \frac{r_k}{2} \ \ {\rm and} \ \ \rho \geq r_*.
$$
It is evident that if  $\theta \lesssim 1/c^\prime$, the wanted estimate holds as long as $r_k/2 \geq r_*$.    
\endproof

\vskip0.3cm
Summing the probability estimate in each stage, the proof of Theorem \ref{thm:main} follows. 

\endproof

\subsection{When $F$ is not bounded} \label{sec:unbounded}
To address the possibility that $F$ might not be bounded, choose any $f \in F$, fix $\eta$ to be named in what follows, and apply $\Phi_\eta$ to $\ell(f-Y)$. Then with probability at least $1-\eta$, 
$$
\left|\Phi_{\eta}\left[\ell(f-Y)\right] - \E \ell(f-Y) \right| \leq c \left(\E \ell^2(f-Y)\right)^{1/2} \sqrt{\frac{\log(1/\eta)}{N}}.
$$
If the norm equivalence $\|\ell(f-Y)\|_{L_2} \leq L \|\ell(f-Y)\|_{L_1}$ holds in $F$, then 
$$
\left|\Phi_{\eta}\left[\ell(f-Y)\right] - \E \ell(f-Y) \right| \leq c \left(\E \ell^2(f-Y)\right)^{1/2} \sqrt{\frac{\log(1/\eta)}{N}} \leq cL \E \ell(f-Y) \sqrt{\frac{\log(1/\eta)}{N}}.
$$

Hence, for $\eta = \exp(-c^\prime(L) N)$, it follows that with probability at least $1-\eta$,
$$
\E \ell(f-Y) \leq 2\Phi_{\eta}\left[\ell(f-Y)\right] \equiv R^2.
$$ 
By the convexity condition
$$
\frac{\|f-f^*\|_{L_2}^2}{B} \leq \E \ell(f-Y) - \E \ell(f^*-Y) \leq \E \ell(f-Y) \leq R^2,
$$
implying that $f^* \in f + \sqrt{B}RD$. Thus, with probability at least $1-\exp(-c^\prime(L)N)$, one may replace the unbounded set $F$ by its (preliminary) localization $F^\prime=F \cap (f+\sqrt{B}RD)$, resulting in $f^* \in F^\prime$ and
$$
F^\prime \subset f^* + 2\sqrt{B}RD, 
$$
which is a bounded set. 

Now, one may use Theorem \ref{thm:main} for the set $F^\prime$ (and with $\lambda_*$ corresponding to that subset).


\end{document}